\documentclass{amsart}

\usepackage{amssymb,amsfonts,amscd}
\usepackage{mathtools}
\usepackage{enumitem}
\mathtoolsset{showonlyrefs}
\usepackage[colorlinks,linktocpage]{hyperref}
\hypersetup{linkcolor=[rgb]{0,0,0.715}}
\hypersetup{citecolor=[rgb]{0,0.715,0}}
\hypersetup{urlcolor=magenta}

\newtheorem{thm}{Theorem}[section]

\newtheorem{prop}[thm]{Proposition}
\newtheorem{lem}[thm]{Lemma}

\theoremstyle{definition}
\newtheorem{defn}[thm]{Definition}

\theoremstyle{remark}
\newtheorem{rem}[thm]{Remark}

\numberwithin{equation}{section}

\title[2-positive curvature operator and non-proper Busemann]{Examples of open manifolds with 2-positive curvature operator and non-proper Busemann functions}
\author[Ruochen Xue]{Ruochen Xue}
\address[]{Department of Mathematics, University of California,  Santa Barbara, CA, USA.}
\email{ruochenxue@ucsb.edu}

\begin{document}
	
	\begin{abstract}
	    We construct metrics on $\mathbb{R}^n$ with non-proper Busemann function and 2-positive curvature operator. This gives a significant geometric distinction between positive sectional curvature and 2-positive curvature operator.
	\end{abstract}
    

	\maketitle

\tableofcontents

\section{Introduction}
This paper is a continuation of the previous work \cite{Xue_busemann_3} by the same author. In \cite{Xue_busemann_3} the author constructs an explicit metric on $\mathbb{R}^3$ with positive Ricci curvature and non-proper Busemann functions. In this paper, we show that the construction in \cite{Xue_busemann_3} can be generalized to $\mathbb{R}^n$ for any dimension $n\geq 3$ to obtain 2-positive curvature operator.

Given a ray $\gamma$, we can define the Busemann function associated with this ray by $$b_\gamma(x)=\lim\limits_{t\to+\infty} t-d(x,\gamma(t)).$$ 
The \textit{Busemann function at a point} $p\in M$ is defined as $b_p(x)=\sup_{\gamma} b_\gamma(x)$, where $\sup$ is taken over all rays starting at $p$. Following \cite{PW_busemann} and \cite{Xue_busemann_3}, the \textit{Spherical Busemann function} at $p$ is defined as $$\hat{b}_p(x)=\lim\limits_{t\to\infty} t-d(x,S_t(p)),$$
where $S_t(p)=\{q\in M:d_g(p,q)=t\}$. The Spherical Busemann function has already been studied in \cite{Wu79,Shen93}. Clearly, $b_p\le \hat{b}_p$ (see \cite[Section 2.1]{Shen93}) and thus properness of $b_p$ implies properness of $\hat{b}_p$.

Busemann functions are important tools in the study of Riemannian geometry. In particular, for manifolds with nonnegative sectional curvature, the Busemann function at a point is proper and convex for any $p$, see  \cite{CGsoul} and \cite[Section 12.4]{Petersen}. For open manifolds with nonnegative Ricci curvature, $b_p$ is proper if the volume is Euclidean growth \cite{Shen96} or linear growth \cite{Sor98}. But in general, the Busemann function at a point of nonnegative Ricci curved manifold may not be proper. 
\begin{thm}
For any $n\geq3$, there exists a metric $g$ on $M=\mathbb{R}^n$ such that $\operatorname{Ric}_g>0$ and $\hat{b}_p$ is non-proper for any $p\in M$. 
\end{thm}
The $n\geq4$ examples are constructed by Pan-Wei in \cite{PW_busemann} and 3-dimensional example is constructed by the author in \cite{Xue_busemann_3}.
For more references to properties and applications of Busemann functions, we refer to the references of \cite{PW_busemann} and \cite{Xue_busemann_3}. 

Nowadays there is a topic that receives increasing attention in Riemannian geometry: studying manifolds with curvature assumption between sectional curvature and Ricci curvature, which is called intermediate Ricci curvature. The precise definition is as follows:

\begin{defn}[Intermediate Ricci curvature]
Let $(M^n,g)$ be a Riemannian manifold and let
$1\leq k\leq n-1$. For any point $p\in M$ and any
orthonormal $(k+1)$-frame
$\{X,Y_1,\ldots,Y_k\}\subset T_pM$, the
$k$-th intermediate Ricci curvature is defined by
\[
\operatorname{Ric}_k(X;Y_1,\ldots,Y_k)
:=\sum_{i=1}^{k}\sec(X,Y_i).
\]
We say that $(M^n,g)$ has positive $k$-th intermediate
Ricci curvature, denoted by $\operatorname{Ric}_k>0$,
if
\[
\operatorname{Ric}_k(X;Y_1,\ldots,Y_k)>0
\]
for every $p\in M$ and every orthonormal
$(k+1)$-frame $\{X,Y_1,\ldots,Y_k\}\subset T_pM$.
\end{defn}

\begin{rem}
The intermediate Ricci curvature interpolates between
sectional curvature and Ricci curvature. Indeed,
\[
\operatorname{Ric}_1(X;Y)=\sec(X,Y)
\]
and
\[
\operatorname{Ric}_{n-1}(X;Y_1,\ldots,Y_{n-1})
=\operatorname{Ric}(X,X).
\]
Moreover, for $1\leq k\leq n-2$, one has
\[
\operatorname{Ric}_k>0
\quad\Longrightarrow\quad
\operatorname{Ric}_{k+1}>0.
\]
\end{rem}

Intermediate Ricci curvature was already studied in \cite{Wu87,Shen93}. Many classic results with sectional or Ricci curvature bounds have already been generalized to intermediate Ricci curvature bound. For examples, Synge type theorem\cite{Wil97}, volume comparison and Heintze–Karcher inequality\cite{Cha20}, maximal symmetry rank bound and rigidity\cite{Mou22a,Mou22b,KM24}, Gromov's Betti number bound\cite{RW23}, Sobolev and Log-Sobolev inequalities\cite{Wang24,MW24,LR24}. For more references on intermediate Ricci curvature, we refer to \cite{intermediate_ricci}.

In this paper we shows that, contradicting to positive sectional curvature, even $\operatorname{Ric_2}>0$ cannot guarentee properness of $b_p$. In fact, we can prove a stronger result:

\begin{thm}\label{main}
For any $n\geq3$, there exists a metric $g$ on $M=\mathbb{R}^n$ such that $M$ has 2-positive curvature operator and $\hat{b}_p$ is non-proper for any $p\in M$.
\end{thm}

Here we use the definition of curvature operator by 
$$\langle\mathcal{R}(X\wedge Y),Z\wedge W\rangle
=\langle\operatorname{Rm}(X,Y)W,Z\rangle$$
for all $X,Y,Z,W\in TM$. $\mathcal{R}$ is a self-adjoint operator on $\Lambda^2 TM$. We denote the eigenvalues of $\mathcal{R}$ by $$\lambda_1\leq\lambda_2\leq\cdots\leq\lambda_n.$$ 
As in \cite{BW08}, we say $M$ has 2-positive curvature operator if sum of its two smallest eigenvalues is positive, that is 
$$\lambda_1+\lambda_2>0$$ 
for any point $p\in M$. 

\begin{rem}
The requirement of 2-positive curvature operator can imply $\operatorname{Ric_2}>0$. In fact, for any orthonormal triple $X,Y_1,Y_2\in T_pM$, the bivectors $X\wedge Y_1$ and $X\wedge Y_2$ are orthonormal in $\Lambda^2T_pM$. Thus
$\operatorname{Ric}_2(X;Y_1,Y_2)=
\sum_{i=1}^{2}\langle\mathcal R(X\wedge Y_i),X\wedge Y_i\rangle\geq\lambda_1+\lambda_2>0,$ 
where the last inequality follows by Ky Fan's minimum principle. But 2-positive curvature operator is strictly stronger than $\operatorname{Ric}_2>0$. For example, in \cite{devito25}, they construct metrics with positive $\operatorname{Ric_2}$ on $\mathbb{S}^6\times\mathbb{S}^7$ and $\mathbb{S}^7\times\mathbb{S}^7$ (and infinite many examples in dimensions 13, 14). But by the remarkable result \cite{BW08} of B\"ohm and Wilking, any compact simply connected manifold with 2-positive curvature operator is diffeomorphic to a sphere. 
\end{rem}

\begin{rem}
In \cite{Shen93}, Shen proved that if $M$ has $\operatorname{Ric_k}>0$ and proper Spherical Busemann function, then $M$ has the homotopy type of a CW-complex with (possibly infinite many) cells of dimension $\leq k-1$. Our result shows that even in $\operatorname{Ric_2}>0$ case, the properness of $\hat{b}_p$ is not obtained directly by the curvature assumption. 
\end{rem}

\begin{rem}
In \cite{PW_busemann}, Pan-Wei consider the doubly warped product metric $g=dr^2+f(r)^2ds_{k-1}^2+h(r)^2 ds_1^2$ on $[0,\infty)\times S^{k-1}\times S^1$ and then use the fundamental group action to lift this metric to universal cover. We remark that their method cannot give positive $\operatorname{Ric_2}$ for $n\geq4$. So in our construction, we need the warping functions $h$ and $f$ depend both on $r$ and $z$. In fact, we have the following (which is obtained by Dr. Jihye Lee before):
\end{rem}

\begin{prop}
Consider the metric 
\[
g=dr^2+h(r)^2dz^2+f(r)^2g_{\mathbb{S}^{n-2}},
\] 
on $\mathbb{R}^n,n\geq4$, where $f,h\in C^\infty([0,\infty))$ satisfy
\[
f(0)=0,\qquad f'(0)=1,\qquad
h(0)>0,\qquad h'(0)=0,
\]
Then $\operatorname{Ric_2}>0$ cannot hold everywhere.
\end{prop}

\begin{proof}
By the curvature formulas for doubly warped products,
we have
\[
\sec(e_1,e_2)=-\frac{h''}{h},
\qquad
\sec(e_1,U_i)=-\frac{f''}{f},
\qquad
\sec(e_2,U_i)=-\frac{f'h'}{fh},
\]
where $\{e_1=\partial_r,e_2=1/h\partial_z,U_1,\cdots,U_{n-2}\}$ is an orthonormal basic, $U_1,\cdots,U_{n-1}$ are orthonormal lifting of tangent vectors of $\mathbb{S}^{n-2}$. Since $n\geq 4$, we may choose two orthonormal
vectors $U_1,U_2$ tangent to the spherical factor. Then, $\operatorname{Ric_2}>0$ gives
$$0<\operatorname{Ric}_2(e_1;U_1,U_2)=\sec(e_1,U_1)+\sec(e_1,U_2)=-2\frac{f''}{f}.$$
Hence $f''<0$. Since $f(0)=0$ and $f'(0)=1$,
the concavity of $f$ implies $0<f(r)\leq r$ for all $r>0$.

On the other hand,
$$
0<\operatorname{Ric}_2(e_2;e_1,U_1)=\sec(e_2,e_1)+\sec(e_2,U_1)=-\frac{h''}{h}-\frac{f'h'}{fh}=-\frac{(fh')'}{fh}.
$$
Consequently,$(fh')'<0.$ Since $(fh')(0)=0$, the function $fh'$ is strictly decreasing and negative on $(0,\infty)$.
Fix $r_0>0$ and set $c:=-f(r_0)h'(r_0)>0.$ Then $f(r)h'(r)\leq -c$ for all $r\geq r_0$. Thus
$h'(r)\leq-\frac{c}{f(r)}\leq-\frac{c}{r}.$
Integrating from $r_0$ to $r$ yields
\[
\begin{aligned}
h(r)
&=h(r_0)+\int_{r_0}^{r}h'(s)\,ds\\
&\leq h(r_0)-c\int_{r_0}^{r}\frac{ds}{s}\\
&=h(r_0)-c\log\frac{r}{r_0}
\longrightarrow-\infty,
\end{aligned}
\]
which is a contradiction.
\end{proof}

The idea of proving Theorem \ref{main} is very similar to \cite {Xue_busemann_3}. We give a criterion to exclude non-radial rays, thus both the Busemann function and the Spherical Busemann function are non-proper. To obtain 2-positive curvature operator, we perturb a metric $g_0$ with nonnegative curvature operator a little bit to a 2-positive curvature operator metric while keeping those properties that guarantee non-proper Busemann functions. The main difference here is that we need to obtain the positivity of a $2\times2$ Hessian matrix $A$, not just the trace of it.

The paper is organized as follows: In section \ref{curv_operator}, we compute the matrix of the curvature operator. In section \ref{nonproper}, we give and prove a criterion for non-proper Busemann functions. In section \ref{2-positive}, we give and prove a criterion for 2-positive Ricci curvature. Finally, in section \ref{explicit}, we give the explicit metric and verify this metric satisfies those requirements in sections \ref{nonproper} and \ref{2-positive}. We refer to \cite{Xue_busemann_3} for more detailed explanations of the construction.

\textbf{Acknowledgments.} The author would like to express his sincere gratitude to his PhD advisor Professor Guofang Wei for her invaluable support, and his academic brother Yusen Xia for passing the question from his advisor to him. He also thanks Professor Jiayin Pan for many useful discussions.

\textbf{AI disclosure statement.} After completing the main parts of \cite{Xue_busemann_3}, the author is considering whether he should add a section to generalize the construction in dimension 3 to all dimensions, since the examples of non-proper Busemann functions for $n\geq4$ had already been constructed in \cite{PW_busemann}. After a casual chat with Yusen Xia, the author realized that the construction in dimension 3 should be able to give positive $\operatorname{Ric_2}$ in any dimensions with some small modifications. Chat GPT 6.2 is used to verify some calculations, and the author simplified some arguments and calculations by Chat GPT 6.2. The author verified all
mathematical arguments and takes full responsibility for their correctness.
\section{The curvature operator}\label{curv_operator}
We consider the metric on $M=\mathbb{R}^n=\mathbb{R}^{m+1}\times\mathbb{R}$ 
of the form 
\begin{equation}\label{metric}
g=dr^2+h(r,z)^2dz^2+f(r,z)^2g_{\mathbb{S}^m},
\end{equation}
where $g_{\mathbb{S}^m}$ denotes the standard round metric on the unit sphere, $m=n-2$.
Let
\[
N=[0,\infty)\times\mathbb{R},\qquad
g_N=dr^2+h(r,z)^2dz^2.
\]
be the quotient space of $M$ by the action of $\mathbb{R}^m$. Thus
\[
g=g_N+f^2g_{\mathbb{S}^m}.
\]

Let $e_1=\partial_r,e_2=h^{-1}\partial_z$ and $U_1,U_2,\cdots,U_m$ be orthonormal lifting of tangent vectors of $\mathbb{S}^m$. Then 
$\{e_1,e_2,U_1,\cdots,U_m\}$ is an orthonormal basis of $T_p M$ at any $p\in M$. Then
\begin{equation}\label{basis}
\{e_1\wedge e_2, e_1\wedge U_i,e_2\wedge U_i,U_i\wedge U_j\}_{i,j=1,\cdots, m} 
\end{equation}
is an orthonormal basis for $\wedge^2 T_pM$  for any $p\in M$. Under this basis, we calculate the matrix of the curvature operator.

By direct calculations, the Gauss curvature of $(N,g_N)$ is $K=K(r,z)=-h_{rr}/h$, thus 
\begin{equation}\label{K}
    \langle\mathcal{R}(e_1\wedge e_2),
    e_1\wedge e_2\rangle
    =K=-\frac{h_{rr}}{h}.
\end{equation}

For any horizontal vectors $X,Y$, the warped product curvature formula gives
\[
    R(U_i,X)Y
    =-\frac{\operatorname{Hess}_N f(X,Y)}{f}U_i.
\]
If we define 
$$A(X,Y):=-\frac{\operatorname{Hess}_N f(X,Y)}{f},$$
Then 
\begin{align}
 \langle\mathcal{R}(X\wedge U_i),Y\wedge U_j\rangle
    &=\langle R(U_i,X)Y,U_j\rangle\\
    &=-\frac{\operatorname{Hess}_N f(X,Y)}{f}\delta_{ij}\\
    &=A(X,Y)\delta_{ij}.
\end{align}
Thus 
\begin{equation}\label{mixed}
\langle\mathcal R(e_i\wedge U_j),e_k\wedge U_l\rangle
  =A_{ik}\delta_{jl}.
\end{equation}
Where 
\begin{equation}\label{A}
A=
    \begin{pmatrix}
        A_{11}&A_{12}\\
        A_{12}&A_{22}
    \end{pmatrix}
    =
        \begin{pmatrix}
        A(e_1,e_1)&A(e_1,e_2)\\
        A(e_2,e_1)&A(e_2,e_2)
    \end{pmatrix}
\end{equation}
and
\begin{align}\label{A_entries}
    A_{11}
    &=-\frac{f_{rr}}{f},\\
    A_{12}=A_{21}
    &=-\frac{f_{rz}}{hf}
      +\frac{h_rf_z}{h^2f},\\
    A_{22}
    &=-\frac{h_rf_r}{hf}
      -\frac{f_{zz}}{h^2f}
      +\frac{h_zf_z}{h^3f}.
\end{align}

Fix a base point $(r,z)$, and consider the spherical fiber
$\Sigma=\{(r,z)\}\times\mathbb{S}^m.$ Let $U,V$ be lifts of vector fields on $\mathbb{S}^m$ and let $X$ be the lift of a vector field on $N$. By the Koszul formula, we have
\begin{align}
    2\langle\mathrm{II}(U,V),X\rangle
    &=2\langle\nabla_U V,X\rangle\\
    &=-X\langle U,V\rangle\\
    &=-X\left(f^2g_{\mathbb{S}^m}(U,V)\right)\\
    &=-2f(Xf)g_{\mathbb{S}^m}(U,V)\\
    &=-2\frac{Xf}{f}\langle U,V\rangle\\
    &=-\frac{2}{f}\langle U,V\rangle
      \langle\nabla^N f,X\rangle.
\end{align}
Thus
\[
    \mathrm{II}(U,V)
    =-\frac{\langle U,V\rangle}{f}\nabla^N f,
\]
where

    $$\nabla^N f=f_r e_1+\frac{f_z}{h}e_2.$$

By the Gauss equation,
\begin{align*}
    R(U_i,U_j,U_k,U_l)
    &=R^\Sigma(U_i,U_j,U_k,U_l)-\langle\mathrm{II}_{ik},\mathrm{II}_{jl}\rangle
    +\langle\mathrm{II}_{il},\mathrm{II}_{jk}\rangle\\
    &=\frac{1}{f^2}
    (\delta_{ik}\delta_{jl}-\delta_{il}\delta_{jk})
    -\frac{|\nabla^N f|^2}{f^2}
    (\delta_{ik}\delta_{jl}-\delta_{il}\delta_{jk})\\
    &=\frac{1-|\nabla^N f|^2}{f^2}
    (\delta_{ik}\delta_{jl}-\delta_{il}\delta_{jk}).
\end{align*}
Thus
\begin{align}\label{vertical}
    \langle\mathcal{R}(U_i\wedge U_j), U_i\wedge U_j\rangle
    &=R(U_i,U_j,U_i,U_j)\\
    &=\frac{1-|\nabla^N f|^2}{f^2}\\
    &=\frac{1-f_r^2-h^{-2}f_z^2}{f^2}.
\end{align}

If we denote
\begin{equation}\label{C}
    K_{Sph}:= \frac{1-f_r^2-h^{-2}f_z^2}{f^2}
\end{equation}
Then
$$
    \langle\mathcal{R}(U_i\wedge U_j),
    U_k\wedge U_l\rangle
    =K_{Sph}\delta_{ik}\delta_{jl}.
$$

By the $O(m+1)$-symmetry of $\mathbb{S}^m$, for any $U_i$, there exists an isometry that changes $U_i$ to $-U_i$. Because isometry preserves curvature, it is easy to see that terms in curvature operator matrix involving odd many $U_i$'s must vanish, thus all other terms in the curvature operator matrix other than \eqref{K}, \eqref{mixed}, \eqref{vertical} must vanish. 

Combining above discussions, the curvature operator $\mathcal{R}$ has the following block diagonal form under the orthonormal basis \eqref{basis}:
\begin{equation}\label{curvature-operator}
    \mathcal{R}=
    \begin{pmatrix}
        K & 0 & 0 & \cdots & 0 & 0 & 0 & \cdots & 0\\
        0 & A & 0 & \cdots & 0 & 0 & 0 & \cdots & 0\\
        0 & 0 & A & \cdots & 0 & 0 & 0 & \cdots & 0\\
        \vdots & \vdots & \vdots & \ddots & \vdots
        & \vdots & \vdots & \ddots & \vdots\\
        0 & 0 & 0 & \cdots & A & 0 & 0 & \cdots & 0\\
        0 & 0 & 0 & \cdots & 0 & K_{Sph} & 0 & \cdots & 0\\
        0 & 0 & 0 & \cdots & 0 & 0 & K_{Sph} & \cdots & 0\\
        \vdots & \vdots & \vdots & \ddots & \vdots
        & \vdots & \vdots & \ddots & \vdots\\
        0 & 0 & 0 & \cdots & 0 & 0 & 0 & \cdots & K_{Sph}
    \end{pmatrix},
\end{equation}
where $K,A,K_{Sph}$ are as in \eqref{K}, \eqref{A}, \eqref{C}. The $2\times 2$ matrix $A$ occurs $m$ times and the scalar $K_{Sph}$ occurs $\binom{m}{2}$ times along the diagonal.

\section{A criterion for non-proper Busemann functions}\label{nonproper}
In this section, we give some requirements for warping functions $h$ and $f$ in \eqref{metric} to guarantee non-proper Busemann functions. The following criterion is the same as in \cite[section 3]{Xue_busemann_3}.

\begin{thm}\label{busemann}
Under the following conditions of $h$ and $f$:
\begin{enumerate} [label=(\roman*), series=cond]
    \item\label{i}
    The functions $h$ and $f/r$ are smooth functions of $(r^2,z)$, both taking the value $1$ at $r=0$. For every $r>0$ and $z\in\mathbb{R}$,
    \[
        \frac12\leq h(r,z)\leq 1,\qquad
        f(r,z)>0,\qquad f(r,z)^2\leq r.
    \]

    \item\label{ii}
    For every $r>0$ and $z\in\mathbb{R}$,
    \[
        h_r(r,z)<0.
    \]

    \item\label{iii}
    For every $0<c_1<c_2$, there exist $R,c>0$ such that
    \[
        \inf_{\substack{r\geq R\\ c_1r\leq |z|\leq c_2r}}
        \bigl(-r h_r(r,z)\bigr)\geq c.
    \]

    \item\label{iv}
    Whenever $|z|\to\infty$ and $r/|z|\to 0$, including along the axis $r=0$, one has
    \[
        z^2 K(r,z)\longrightarrow +\infty.
    \]
\end{enumerate}
Then for every $p\in M$ we have 
\[    
\hat{b}_p(x)=b_p(x)=r(x)-r(p).
\]
In particular, both $\hat{b}_p$ and $b_p$ are non-proper.
\end{thm}

\begin{rem}
We briefly explain for what these conditions are used. A detailed explanation can be found in \cite[Section 3]{Xue_busemann_3}. Under condition \ref{i}, the metric $g$ extends smoothly to the $z$-axis, the metric $g_N$ extends smoothly and evenly to a metric on the doubled plane $\tilde{N}=\mathbb{R}^2$, both metrics are complete and the projection of any ray of $M$ to $N$ is still a ray. Conditions \ref{ii} and \ref{iii} force any geodesic in $N$ to enter the $z$-axis nearby region $r/|z|\to0$ for large enough $r$. Finally, in condition \ref{iv}, the subquadratic growth of $K$ near $z$-axis contradicts the second variation formula, which excludes all non-radial rays, that is, any ray in $M$ must take the form $\gamma(t)=(t+r_0,z_0,\omega_0)$ where $r_0\in[0,\infty),z_0\in\mathbb{R},\omega_0\in\mathbb{S}^{n-2}$ are constants (this kind of ray is called \textit{radial}). The following lemma combines \cite[Lemma 3.1, Lemma 3.2 and Theorem 3.3]{Xue_busemann_3}
\end{rem}

\begin{lem}\label{3-dim}
For the metric $g=dr^2+h(r,z)^2dz^2+f(r,z)^2d\theta^2,\quad\theta\in \mathbb{S}^1$ on $\mathbb{R}^3$, if $h$ and $f$ satisfies conditions \ref{i}, \ref{ii}, \ref{iii}, \ref{iv} in Theorem \ref{busemann}. Then any ray in $(\mathbb{R}^3,\hat{g})$ must be radial, that is, of the form $\gamma(t)=(t+r_0,z_0,\theta_0)$ where $r_0\in[0,\infty),z_0\in\mathbb{R},\theta_0\in\mathbb{S}^{1}$ are constants. Moreover, the Busemann function at any point $p\in\mathbb{R}^3$ is $b_p(x)=r(x)-r(p)$.
\end{lem}

\begin{proof}[Proof of Theorem \ref{busemann}]
Let $\gamma(t)=(u(t),z(t))$ be a ray from $p\in M$. Choose a 2-dimensional linear subspace $E\subset\mathbb R^{m+1}$
containing $u(0)$ and $\dot u(0)$. Since $h$ and $f$ only depends on $r,z$, The orthogonal reflection fixing $E$ and negating $E^\perp$, extended by the identity in $z$, is an isometry, and $M_E = E\times \mathbb{R}$ is the fixed point set of this isometry, thus $M_E$ is totally geodesic. Since the starting point $\gamma(0)=p$ and initial speed $\dot{\gamma}(0)$ both lie in the totally geodesic submanifold $M_E$, thus $\gamma\subset M_E$ and $g_{M_E}=dr^2+h(r,z)^2dz^2+f(r,z)^2d\theta^2.$ By Lemma \ref{3-dim}, $\gamma$ must be radial:
$$\gamma(t)=(t+r_0,z_0,\omega_0).$$

We compute the Busemann function associated with $\gamma$. 
For any $x=(\bar{x},z(x))\in M$. Choose a 2-dimensional linear subspace $F\subset\mathbb R^{m+1}$ containing both
$\bar{x}$ and $\omega_0$. The 3-dimensional totally geodesic submanifold $M_F:=F\times\mathbb R$ contains both $x$ and the ray $\gamma$. By Lemma \ref{3-dim} 
\[
    \lim_{t\to\infty}
    \bigl(t-d_{M_F}(x,\gamma(t))\bigr)
    =r(x)-r(p).
\]
On the other hand, since $d_M\leq d_{M_F}$ on $M_F$ and $r$ is $1$-Lipschitz, we have
\[
\begin{aligned}
    t-d_{M_F}(x,\gamma(t))
    &\leq t-d_M(x,\gamma(t))\\
    &\leq t-r(\gamma(t))+r(x)\\
    &=r(x)-r(p).
\end{aligned}
\]
Letting $t\to\infty$ gives
\[
    b_\gamma(x)=r(x)-r(p).
\]
Since this holds for every ray emanating from $p$, we have
\[
    b_p(x)
    =\sup_{\gamma(0)=p}b_\gamma(x)
    =r(x)-r(p).
\]

By \cite[Lemma 3.5]{Xue_busemann_3}, if $b_p(x)=r(x)-r(p)$ for any $p,x\in M$. Then for any sequence $q_j$ that escapes all compact subsets of $M$, we have $d_g(x,q_j)-d_g(p,q_j)\longrightarrow r(p)-r(x).$ Then by \cite[Theorem 3.4]{Xue_busemann_3}, $\hat{b}_p(x)=b_p(x)=r(x)-r(p)$. Thus both $b_p$ and $\hat{b}_p$ are not proper.
\end{proof}

\section{A criterion for 2-positive curvature operator}\label{2-positive}
In this section, we give requirements for $h$ and $f$ to guarantee 2-positive curvature operator. 

By \eqref{curvature-operator}, the eigenvalues of $\mathcal{R}$ are $K,K_{Sph}$ and eigenvalues $\lambda_1\leq\lambda_2$ of the $2 \times 2$ matrix $A$. In section \ref{nonproper}, we know the Busemann function of the doubled plane $(\tilde{N},g_N)$ is non-proper, thus the Gaussian curvature $K$ cannot be positive everywhere. In order to obtain 2-positivity of $\mathcal{R}$. We want all eigenvalues of $\mathcal{R}$ other than $K$ be positive and their sums with $K$ be also positive. That is,
$$      
\lambda_1>0,\qquad
K_{Sph}>0,\qquad
K+\lambda_1>0,\qquad
K+K_{Sph}>0.
$$
In other words, we need 
\begin{equation}\label{matrix-criterion}
    \begin{cases}
        A+\min\{K,0\}I_2>0,\\[6pt]
        K_{Sph}>|K|.
    \end{cases}
\end{equation}
where the first inequality is the positivity of a $2 \times 2$ matrix.

\begin{rem}
In \cite{Xue_busemann_3}, to obtain a positive Ricci curvature when $n=3$, we need 
$$A+KI_2>0,\quad \text{tr}(A)>0.$$
The main difference is that here we want the positivity of the matrix $A$, not just it's trace, and we have one more term $K_{Sph}$ to control.
\end{rem}

The idea of constructing a metric with 2-positive Ricci curvature is to perturb a metric $g_0$ with nonnegative curvature operator. We use the same initial function as in \cite[Section 4]{Xue_busemann_3}.

We consider the initial metric 
$$h_0=1,\quad f_0(r)=\frac{r}{(1+r^2)^{1/4}}, \quad g_0=dr^2+dz^2+f_0^2g_{\mathbb{S}^m}.$$
For later use, we introduce the functions
\[
    q:=\frac{r^2}{1+r^2},
\]
and
\begin{equation}\label{w-kappa}
\begin{aligned}
    w&:=\frac{f_0'}{f_0}
    =\frac{2+r^2}{2r(1+r^2)}
    =\frac{1-q/2}{r},\\[6pt]
    \kappa&:=-\frac{f_0''}{f_0}
    =\frac{6+r^2}{4(1+r^2)^2}
    \geq\frac{1}{4(1+r^2)}.
\end{aligned}
\end{equation}

Now we compute the corresponding eigenvalues of the curvature operator of this initial metric. we have
\[
    K_0=0,\qquad
    A_0=
    \begin{pmatrix}
        \kappa&0\\
        0&0
    \end{pmatrix},
\]
and
\begin{align}\label{C_0}
    K_{Sph,0}
    &= \frac{1-(f_0')^2}{f_0^2}\\
    &= \frac{\sqrt{1+r^2}}{r^2}
       -\frac{(2+r^2)^2}{4r^2(1+r^2)^2}\\
    &= \frac{\sqrt{1+r^2}}{r^2}
       -\frac{1}{r^2}+\frac{1}{r^2}
       -\frac{(2+r^2)^2}{4r^2(1+r^2)^2}\\
    &= \frac{1}{\sqrt{1+r^2}+1}
       +\frac{4+3r^2}{4(1+r^2)^2}\\
    &\geq \frac{1}{2\sqrt{1+r^2}}>0.
\end{align}
Thus the curvature operator $\mathcal{R}_{g_0}$ is nonnegative but not 2-positive.

\begin{rem}
As $r\to\infty$, we have
\[
    \kappa(r)\sim\frac{1}{4r^2},
    \qquad
    K_{Sph,0}(r)\sim\frac{1}{r}.
\]
Thus if the perturbation satisfies
\[
    |K|\lesssim\kappa,\qquad K_{Sph}\gtrsim K_{Sph,0},
\]
then $K_{Sph}>|K|$ is easy to obtain. So the main difficulty here is the $0$-eigenvalue of $A$.
\end{rem}

Let 
\begin{equation}\label{h_f}
h=h_0-a=1-a,\quad f=f_0(1-b)
\end{equation}
be the perturbed warping functions where $a,b$ are smooth functions of $r^2,z$ and satisfy
\[
    a(0,z)=b(0,z)=0,\qquad
    0\leq a,b\leq\frac12.
\]

For convenience, we define
\begin{equation}\label{S}
    S:=h^2(1-b)\bigl(A+\min\{K,0\}I_2\bigr)
    =
    \begin{pmatrix}
        S_{11}&S_{12}\\
        S_{12}&S_{22}
    \end{pmatrix}.
\end{equation}
Then the positivity of $A$ is equivalent to the positivity of $S$. Plugging \eqref{h_f} into \eqref{A_entries} we have:
\begin{equation}\label{S-components}
\begin{aligned}
    S_{11}
    &=h^2(1-b)\kappa+h^2(b_{rr}+2wb_r)
      +h(1-b)\min\{a_{rr},0\},\\[4pt]
    S_{12}
    &=h(b_{rz}+wb_z)+a_rb_z,\\[4pt]
    S_{22}
    &=h(1-b)\bigl(wa_r+\min\{a_{rr},0\}\bigr)
      +b_{zz}-ha_rb_r+\frac{a_zb_z}{h}.
\end{aligned}
\end{equation}

We consider a family of metrics $h_t=1-ta,\quad f_t=f_0(1-tb).$ As we mentioned above, $S_{22}=0$ when $t=0$ in the initial metric $g_0$. So, it is natural to require $\partial_t(S_{22}(t))>0$ at $t=0$. We compute the derivative of $S_{22}(t)$. Since
\[
    \min\{ta_{rr},0\}=t\min\{a_{rr},0\},
\]
we have
\begin{align*}
    S_{22}(t)
    &=th_t(1-tb)
      \bigl(wa_r+\min\{a_{rr},0\}\bigr)
      +tb_{zz}-t^2h_ta_rb_r
      +\frac{t^2}{h_t}a_zb_z\\
    &=t\bigl(wa_r+b_{zz}
      +\min\{a_{rr},0\}\bigr)+O(t^2).
\end{align*}
Thus 
 \begin{equation}
    \left.\frac{d}{dt}S_{22}(t)
    \right|_{t=0}
    = wa_r+b_{zz}+\min\{a_{rr},0\}.
\end{equation}
This motivates the following definitions:
\[
    L_0:=wa_r+b_{zz},
    \qquad
    L_1:=wa_r+a_{rr}+b_{zz},
\]
and
\begin{equation}\label{L-star}
    L_*:=\min\{L_0,L_1\}
    = wa_r+b_{zz}+\min\{a_{rr},0\}.
\end{equation}

The following theorem gives a criterion for 2-positive curvature operator:

\begin{thm}\label{perturbed-two-positive}
Let $a,b$ as in \eqref{h_f} and satisfy the condition:
\begin{enumerate}[resume*=cond]
    \item\label{v}
    For every $z\in\mathbb{R}$, we have $a_{rr}(0,z)>0$, and the following inequalities hold for all $r>0$.
    \begin{align}
        L_*= wa_r+b_{zz}+\min\{a_{rr},0\} &>0,
        \label{cond:pert-L}\\[4pt]
        |a_{rr}|+|b_{rr}+2wb_r|
        &\leq\frac{\kappa}{16},
        \label{cond:pert-radial}\\[4pt]
        (a+b)(|a_{rr}|+w|a_r|)
        +|a_rb_r|+2|a_zb_z|
        &\leq\frac{L_*}{2},
        \label{cond:pert-height}\\[4pt]
        \bigl(|b_{rz}+wb_z|+|a_rb_z|\bigr)^2
        &\leq\frac{\kappa L_*}{64},
        \label{cond:pert-mixed}\\[4pt]
        r\bigl(|b_r|+2|b_z|\bigr)
        &\leq\frac{q}{4}.
        \label{cond:pert-sphere}
    \end{align}
\end{enumerate}

Then the curvature operator $\mathcal{R}_g$ is $2$-positive.
\end{thm}

\begin{proof}
Since $1/2\leq h,1-b\leq1$, it follows from \eqref{cond:pert-radial} that
\begin{align*}
    S_{11}
    &=h^2(1-b)\kappa+h^2(b_{rr}+2wb_r)
      +h(1-b)\min\{a_{rr},0\}\\
    &\geq\frac{\kappa}{8}
      -|b_{rr}+2wb_r|-|a_{rr}|\\
    &\geq\frac{\kappa}{8}-\frac{\kappa}{16}
    =\frac{\kappa}{16}>0.
\end{align*}
On the other hand, 
\begin{align*}
    S_{22}-L_*
    &=\bigl(h(1-b)-1\bigr)
      \bigl(wa_r+\min\{a_{rr},0\}\bigr)
      -ha_rb_r+\frac{a_zb_z}{h}.
\end{align*}
Since
\[
    0\leq1-h(1-b)=a+b-ab\leq a+b
\]
and $h^{-1}\leq2$, we obtain from
\eqref{cond:pert-height} that
\begin{align*}
    |S_{22}-L_*|
    &\leq(a+b)(|a_{rr}|+w|a_r|)
      +|a_rb_r|+2|a_zb_z|\\
    &\leq\frac{L_*}{2}.
\end{align*}
Consequently, by \eqref{cond:pert-L},
\[
    S_{22}\geq L_*-|S_{22}-L_*|
    \geq\frac{L_*}{2}>0.
\]
Moreover, by \eqref{cond:pert-mixed},
\begin{align*}
    S_{12}^2
    &=\bigl(h(b_{rz}+wb_z)+a_rb_z\bigr)^2\\
    &\leq\bigl(|b_{rz}+wb_z|+|a_rb_z|\bigr)^2
    \leq\frac{\kappa L_*}{64}.
\end{align*}
Combining the above estimates, we obtain
\begin{align*}
    \det S
    &=S_{11}S_{22}-S_{12}^2\\
    &\geq\frac{\kappa L_*}{32}
      -\frac{\kappa L_*}{64}=\frac{\kappa L_*}{64}>0.
\end{align*}
Thus the matrix $S$ is positive definite and so is $A$. 

We next compare $K_{Sph}$ with $|K|$. By \eqref{cond:pert-radial}, we have
\[
    |K|=\frac{|a_{rr}|}{h}
    \leq2|a_{rr}|
    \leq\frac{\kappa}{8}.
\]
Recall that
\[
    f_0'=\frac{f_0}{r}\left(1-\frac{q}{2}\right),
    \qquad
    \frac{f_0}{r}=(1+r^2)^{-1/4}\leq 1.
\]
Using $f=f_0(1-b)$, $h\geq 1/2$ and
\eqref{cond:pert-sphere}, we obtain
\begin{align*}
    |\nabla^N f|
    &=\sqrt{f_r^2+h^{-2}f_z^2}\\
    &\leq |f_r|+2|f_z|\\
    &\leq f_0'+f_0(|b_r|+2|b_z|)\\
    &\leq f_0'+\frac{qf_0}{4r}\\
    &=f_0'+\frac12\left(\frac{f_0}{r}-f_0'\right)\\
    &\leq f_0'+\frac12(1-f_0')\\
    &=\frac{1+f_0'}{2}.
\end{align*}
It follows that
\[
    |\nabla^N f|^2
    \leq\left(\frac{1+f_0'}{2}\right)^2
    \leq\frac{1+(f_0')^2}{2}.
\]
Since $f\leq f_0$, we deduce that
\begin{align*}
    K_{Sph}
    &=\frac{1-|\nabla^N f|^2}{f^2}\\
    &\geq\frac{1-(f_0')^2}{2f_0^2}\\
    &=\frac{K_{Sph,0}}{2}.
\end{align*}
Recall that
\[
    K_{Sph,0}\geq\frac{1}{2\sqrt{1+r^2}},
    \qquad
    \kappa\leq\frac{3}{2(1+r^2)}.
\]
Consequently,
\[
    K_{Sph}\geq\frac{1}{4\sqrt{1+r^2}}
    \geq\frac{\kappa}{6}
    >\frac{\kappa}{8}
    \geq|K|.
\]
This proves \eqref{matrix-criterion}.

It remains to consider the axis. Fix $z\in\mathbb R$ and set
\[
    \alpha=a_{rr}(0,z),\qquad
    \beta=\frac32+3b_{rr}(0,z).
\]
By condition~\ref{v}, $\alpha>0$. Since $b$ is an even function of $r$, $b\geq0$ and $b(0,z)=0$, we have $b_{rr}(0,z)\geq0$, so $\beta>0$. Smoothness in $r^2$ and the boundary values of $a,b$ give
\[
    h=1-\frac{\alpha}{2}r^2+O(r^4),\qquad
    f=r-\frac{\beta}{6}r^3+O(r^5).
\]
Moreover, $h_z=O(r^2)$, $f_z,f_{zz}=O(r^3)$ and
$f_{rz}=O(r^2)$. Substitution into the curvature formulas
yields, as $r\to0^+$,
\[
    K\longrightarrow\alpha,\qquad
    A\longrightarrow
    \begin{pmatrix}\beta&0\\0&\alpha\end{pmatrix},
    \qquad K_{Sph}\longrightarrow\beta.
\]
For the last limit, we used 
$1-f_r^2-h^{-2}f_z^2=\beta r^2+O(r^4)$. 
Thus $\mathcal R_g$ is positive definite on the $z$-axis and $2$-positive on all of $M$.
\end{proof}

\section{The explicit metric}\label{explicit}
In this section, we give the explicit functions $h$ and $f$, then verify all conditions in Theorem \ref{busemann}
and Theorem \ref{perturbed-two-positive}. The idea of choosing these functions are discussed in \cite[Section 5.1, 5.2]{Xue_busemann_3}. Here we need more estimates than in \cite{Xue_busemann_3}.

We set
\[
    u=\sqrt{\frac{1+z^2}{1+r^2}},
    \qquad
    v=\sqrt{1+z^2},
    \qquad
    y(t)=(1+t)^{-1/2},
    \qquad
    q=\frac{r^2}{1+r^2},
\]
and define
\[
    P(u)=y(u)^3,\quad
    P(v)=y(v)^3,\quad
    B(u)=8(1-y(u))^3.
\]
We choose
\begin{align*}
    a(r,z)
    &=\epsilon(P(u)-P(v)),\\
    b(r,z)
    &=\epsilon qB(u).
\end{align*}
The corresponding warping functions are 
\begin{align*}
    h(r,z)&=1-a(r,z),\\
    f(r,z)&=f_0(1-b(r,z)),\quad 
    f_0(r)=\frac{r}{(1+r^2)^{1/4}}.
\end{align*}
\begin{thm}
The functions $h$ and $f$ above satisfy conditions \ref{i}, \ref{ii}, \ref{iii}, \ref{iv} in Theorem \ref{busemann} and condition \ref{v} in Theorem \ref{perturbed-two-positive} for sufficient small $\epsilon$.
\end{thm}

\begin{proof}
\medskip
\noindent
\textit{Step 1. Verify conditions \ref{i}, \ref{ii}, \ref{iii} in Theorem \ref{busemann}.}

Since $a$ and $b$ are smooth functions of $(r^2,z)$ and vanish at $r=0$, both
\[
    h=1-a,\qquad
    \frac{f}{r}=(1+r^2)^{-1/4}(1-b)
\]
extend smoothly as functions of $(r^2,z)$ with value $1$
along the axis. Because $u\leq v$, $P$ is decreasing, and
\[
    0<P\leq 1,\qquad 0\leq B\leq 8,\qquad 0\leq q\leq 1,
\]
we have
\[
    0\leq a\leq\epsilon,
    \qquad
    0\leq b\leq 8\epsilon.
\]
Therefore, for $0<\epsilon\leq 1/16$, we obtain
\[
    0\leq a,b\leq\frac12.
\]     
Thus $1/2\leq h\leq 1$ and $0<f<\sqrt{r}$. This proves condition \ref{i}. 

Since $v$ is independent of $r$ and
\[
    u_r=-\frac{ru}{1+r^2},
    \qquad P'(u)=-\frac{3}{2(1+u)^{5/2}},
\]
we obtain, for $r>0$,
\[
    -rh_r=ra_r
    =\varepsilon rP'(u)u_r
    =-\varepsilon q uP'(u)
    =\frac{3\varepsilon q u}{2(1+u)^{5/2}}>0.
\]
Thus $h_r<0$, proving \ref{ii}. Fix $0<c_1<c_2$. If $r\geq 1$ and $c_1r\leq |z|\leq c_2r$, then $q\geq 1/2$ and
\[
    u=\sqrt{\frac{1+z^2}{1+r^2}}
    \in I:=\left[\frac{c_1}{\sqrt{2}},\sqrt{1+c_2^2}\right].
\]
Since $u\mapsto -uP'(u)$ is continuous and positive on the compact interval $I$, we obtain
\[
    -rh_r=-\varepsilon q uP'(u)
    \geq \frac{\varepsilon}{2}
    \min_{t\in I}\bigl(-tP'(t)\bigr)>0.
\]
This proves \ref{iii} with $R=1$.

\medskip
\noindent
\textit{Step 2. Verify conditions \ref{iv} in Theorem \ref{busemann}.}

Since
\[
    u_r=-\frac{ru}{1+r^2},\qquad
    u_{rr}=\frac{(3q-1)u}{1+r^2},
\]
we obtain
\begin{align*}
    a_{rr}
    &=\varepsilon\bigl(P''(u)u_r^2+P'(u)u_{rr}\bigr)\\
    &=\frac{\varepsilon}{1+r^2}
      \bigl(qu^2P''(u)+(3q-1)uP'(u)\bigr)\\
    &=\frac{\varepsilon}{1+r^2}
      \left(
      \frac{15qu^2}{4(1+u)^{7/2}}
      -\frac{3(3q-1)u}{2(1+u)^{5/2}}
      \right)\\
    &=\frac{3\varepsilon u}{4(1+r^2)(1+u)^{7/2}}
      \bigl(2(1+u)-q(u+6)\bigr).
\end{align*}
As $|z|\to\infty$ and $r/|z|\to0$, we have $u\to\infty$.
Using $0<h\leq1$ and $0\leq q\leq1$, for sufficiently large $u$,
we obtain
\begin{align*}
    z^2K
    &=\frac{z^2a_{rr}}{h}\\
    &=\frac{3\varepsilon}{4h}
      \frac{z^2}{1+r^2}
      \frac{u\bigl(2(1+u)-q(u+6)\bigr)}{(1+u)^{7/2}}\\
    &\geq\frac{3\varepsilon}{4}
      \frac{z^2}{1+r^2}
      \frac{u(u-4)}{(1+u)^{7/2}}\\
    &=\frac{3\varepsilon}{4}
      \frac{z^2}{1+z^2}
      \frac{u^3(u-4)}{(1+u)^{7/2}}\\
    &\sim\frac{3\varepsilon}{4}\sqrt{u}
      \longrightarrow+\infty.
\end{align*}
This proves \ref{iv}.

\medskip
\noindent
\textit{Step 3. Verify $a_{rr}(0,z)>0$ and \eqref{cond:pert-L} in condition \ref{v}.}

Since $u_r=-ru/(1+r^2)$, we have
\[
    u(0,z)=v,\qquad u_r(0,z)=0,\qquad u_{rr}(0,z)=-v.
\]
As $v$ is independent of $r$, it follows that
\begin{align*}
    a_{rr}(0,z)
    &=\varepsilon\bigl(P''(v)u_r(0,z)^2+P'(v)u_{rr}(0,z)\bigr)\\
    &=-\varepsilon vP'(v)
      =\frac{3\varepsilon v}{2(1+v)^{5/2}}>0
      \qquad\text{for all }z\in\mathbb R.
\end{align*}

We next calculate some derivatives:
\begin{align*}
    u_r&=-\frac{ru}{1+r^2},
    &u_{rr}&=\frac{(3q-1)u}{1+r^2},\\
    u_z&=\frac{zu}{v^2},
    &u_{zz}&=\frac{u}{v^4},
\end{align*}
thus
\begin{align}\label{derivatives_1}
    a_r
    &=\varepsilon P'(u)u_r\\
    &=-\frac{\varepsilon r}{1+r^2}uP'(u),\\[4pt]
    a_{rr}
    &=\varepsilon\bigl(P''(u)u_r^2+P'(u)u_{rr}\bigr)\\
    &=\frac{\varepsilon}{1+r^2}
      \bigl(qu^2P''(u)+(3q-1)uP'(u)\bigr),\\[4pt]
    b_{zz}
    &=\varepsilon q\bigl(B''(u)u_z^2+B'(u)u_{zz}\bigr)\\
    &=\varepsilon q\left(
      \frac{z^2u^2}{v^4}B''(u)
      +\frac{u}{v^4}B'(u)\right)\\
    &=\frac{\varepsilon q}{1+r^2}
      \left(
      \frac{z^2}{v^2}B''(u)
      +\frac{1}{v^2}\frac{B'(u)}{u}
      \right).
\end{align}
Recall that
\[
    w=\frac{1-q/2}{r},\qquad
    L_0=wa_r+b_{zz},\qquad
    L_1=wa_r+a_{rr}+b_{zz},\qquad
    L_*=\min\{L_0,L_1\}.
\]
Thus,
{\small
\begin{align}\label{L_0}
    L_0
    &=\frac{\varepsilon}{1+r^2}
      \left[
      \left(1-\frac q2\right)(-uP')
      +\frac{qz^2}{v^2}B''
      +\frac{q}{v^2}\frac{B'}{u}
      \right]\\
    &=\frac{\varepsilon}{1+r^2}
      \left[
      (1-q)(-uP')
      +\frac{qz^2}{v^2}
      \left(-\frac12uP'+B''\right)
      +\frac{q}{v^2}
      \left(-\frac12uP'+\frac{B'}{u}\right)
      \right].
\end{align}
}
Similarly,
\begin{align}\label{L_1}
    L_1
    &=\frac{\varepsilon}{1+r^2}
      \left[
      qu^2P''+\left(\frac{7q}{2}-2\right)uP'
      +\frac{qz^2}{v^2}B''
      +\frac{q}{v^2}\frac{B'}{u}
      \right]\\
    &=\frac{\varepsilon}{1+r^2}
      \left[
      (1-q)(-2uP')
      +\frac{qz^2}{v^2}(R+B'')
      +\frac{q}{v^2}\left(R+\frac{B'}{u}\right)
      \right],
\end{align}
where
\[
    R=R(u):=u^2P''(u)+\frac32uP'(u).
\]
Since
\[
    (1-q)+\frac{qz^2}{v^2}+\frac{q}{v^2}=1,
\]
both expressions in square brackets are convex combinations. Recall $y=(1+u)^{-1/2}$ and set 
$$W=y^3(1-y)$$. 
Since $0<y<1$ we have $0<W<1$. Direct differentiation and using $u=(1-y^2)/y^2$ gives
\begin{align*}
    P'&=-\frac32y^5,
    &P''&=\frac{15}{4}y^7,\\
    B'&=12y^3(1-y)^2,
    &B''&=6y^5(1-y)(5y-3).
\end{align*}
Consequently,
\begin{align*}
    -uP'&=\frac32(1+y)W,\\
    R&=\frac34(1+y)(2-5y^2)W,\\
    \frac{B'}{u}&=\frac{12y^2}{1+y}W.
\end{align*}
In particular,
\begin{equation}\label{P'_B'}
    -uP'\geq\frac32W,\qquad
    -\frac12uP'+\frac{B'}{u}\geq\frac34W.
\end{equation}
Moreover,
\begin{align}\label{R_B'}
    R+\frac{B'}{u}
    &=\frac34W\left[
      (1+y)(2-5y^2)+\frac{16y^2}{1+y}
      \right]\\
    &\geq\frac34W
      \left[(1+y)(2-5y^2)+4y^2(1+y)\right]\\
    &=\frac34W(1+y)(2-y^2)\\
    &\geq\frac34W.
\end{align}
For the two terms involving $B''$, completing the square gives
\begin{align}\label{P'_B''}
    -\frac12uP'+B''
    &=\frac34W\left(1+y-24y^2+40y^3\right)\\
    &=\frac34W\left[
      40y\left(y-\frac38\right)^2
      +6\left(y-\frac{37}{96}\right)^2
      +\frac{167}{1536}
      \right]\\
    &\geq\frac34W\cdot\frac1{12}
     =\frac{W}{16},
\end{align}
and
\begin{align}\label{R_B''}
    R+B''
    &=\frac34W\left(2+2y-29y^2+35y^3\right)\\
    &=\frac34W\left[
      35y\left(y-\frac12\right)^2
      +6\left(y-\frac9{16}\right)^2
      +\frac{13}{128}
      \right]\\
    &\geq\frac34W\cdot\frac1{12}
     =\frac{W}{16}.
\end{align}
Combining the above estimates \eqref{P'_B'} \eqref{R_B'} \eqref{P'_B''} \eqref{R_B''} and \eqref{L_0} \eqref{L_1}, for $i=0,1$, we obtain
\begin{align*}
    L_i
    &\geq\frac{\varepsilon}{1+r^2}
      \left[
      (1-q)\frac{W}{16}
      +\frac{qz^2}{v^2}\frac{W}{16}
      +\frac{q}{v^2}\frac{W}{16}
      \right]\\
    &=\frac{\varepsilon W}{16(1+r^2)}.
\end{align*}
Therefore,
\begin{equation}\label{L-star-lower}
    L_*=\min\{L_0,L_1\}
    \geq\frac{\varepsilon W}{16(1+r^2)}>0.
\end{equation}
This proves \eqref{cond:pert-L} Since $\kappa\geq1/(4(1+r^2))$, we further obtain
\begin{equation}\label{kappa-L-star-lower}
    \kappa L_*
    \geq\frac{\varepsilon W}{64(1+r^2)^2}.
\end{equation}

\medskip
\noindent
\textit{Step 4. Verify \eqref{cond:pert-radial} \eqref{cond:pert-height} \eqref{cond:pert-mixed} \eqref{cond:pert-sphere} in condition \ref{v}.}

We now compute the remaining derivatives of $a$ and $b$.
Since
\[
    q_r=\frac{2r}{(1+r^2)^2},\qquad
    q_{rr}=\frac{2(1-4q)}{(1+r^2)^2},\qquad
    v_z=\frac{z}{v},
\]
we have
\begin{align}\label{derivative_2}
    a_z
    &=\varepsilon\bigl(P'(u)u_z-P'(v)v_z\bigr)
    =\frac{\varepsilon z}{v^2}
      \bigl(uP'(u)-vP'(v)\bigr),\\
    b_r
    &=\varepsilon(q_rB+qB'u_r)
    =\frac{\varepsilon r}{1+r^2}
      \bigl[2(1-q)B-quB'\bigr],\\[6pt]
    b_{rr}
    &=\varepsilon\bigl[q_{rr}B+2q_rB'u_r
      +q(B''u_r^2+B'u_{rr})\bigr]\\
    &=\frac{\varepsilon}{1+r^2}
      \bigl[2(1-q)(1-4q)B
      +q(7q-5)uB'+q^2u^2B''\bigr],\\[6pt]
    b_z
    &=\varepsilon q u_zB'
    =\frac{\varepsilon qzu}{v^2}B'
    =\frac{\varepsilon qz}{1+r^2}\frac{B'}{u},\\[6pt]
    b_{rz}
    &=\frac{\varepsilon r u_z}{1+r^2}
      \bigl[2(1-q)B'-q(B'+uB'')\bigr]
    =\frac{\varepsilon r u_z}{1+r^2}
      \bigl[(2-3q)B'-quB''\bigr].
\end{align}

In what follows, $C>0$ denotes a universal constant independent of $r$, $z$ and $\varepsilon$, whose value
may change from line to line. By direct computation,
\begin{align*}
    |uP'(u)|
    &=\frac32(1+y)W\leq CW,\\
    u^2|P''(u)|
    &=\frac{15}{4}(1-y)(1+y)^2W\leq CW,\\
    |B'(u)|
    &=12(1-y)W\leq CW,\\
    \frac{|B'(u)|}{u}
    &=\frac{12y^2}{1+y}W\leq CW,\\
    |uB''(u)|
    &=6(1-y^2)|5y-3|W\leq CW.
\end{align*}
Moreover, since $u=(1-y^2)/y^2$ we have $uW=y(1-y)(1-y^2)\leq1$ together with $W\leq1$ gives
\begin{align*}
    |uP'(u)|&\leq CW\leq C,\\
    |uB'(u)|&\leq CuW\leq C,\\
    |u^2B''(u)|&\leq CuW\leq C.
\end{align*}
In particular, $|tP'(t)|\leq C$ for all $t>0$. We also have
\[
    0<P(u)\leq1,\qquad 0\leq B(u)\leq8.
\]

Using the above estimates together with $0<q<1$ and
\[
    r|u_z|
    =\frac{ru}{v}\frac{|z|}{v}
    =\frac{r}{\sqrt{1+r^2}}\frac{|z|}{v}
    \leq1,
\]
we obtain
\begin{align}\label{estimate1}
    \frac{|a_r|}{r}
    &=\frac{\varepsilon}{1+r^2}|uP'(u)|
    \leq\frac{C\varepsilon W}{1+r^2},\\[6pt]
    |a_{rr}|
    &\leq\frac{\varepsilon}{1+r^2}
      \bigl(qu^2|P''(u)|+|3q-1|\,|uP'(u)|\bigr)
    \leq\frac{C\varepsilon W}{1+r^2},\\[6pt]
    \frac{|b_z|}{r}
    &=\frac{\varepsilon}{1+r^2}
      r|u_z|\,|B'(u)|
    \leq\frac{C\varepsilon W}{1+r^2},\\[6pt]
    \frac{|b_z|}{v}
    &=\frac{\varepsilon q}{1+r^2}
      \frac{|z|}{v}\frac{|B'(u)|}{u}
    \leq\frac{C\varepsilon W}{1+r^2},\\[6pt]
    |b_{rz}|
    &\leq\frac{\varepsilon r|u_z|}{1+r^2}
      \bigl(|2-3q|\,|B'(u)|+q|uB''(u)|\bigr)
    \leq\frac{C\varepsilon W}{1+r^2}.
\end{align}
Moreover,
{\small
\begin{align}\label{estimate2}
    |a_{rr}|
    &\leq\frac{C\varepsilon W}{1+r^2}
    \leq\frac{C\varepsilon}{1+r^2},\\[6pt]
    \frac{|b_r|}{r}
    &\leq\frac{\varepsilon}{1+r^2}
      \bigl(2(1-q)B(u)+q|uB'(u)|\bigr)
    \leq\frac{C\varepsilon}{1+r^2},\\[6pt]
    |b_{rr}|
    &\leq\frac{\varepsilon}{1+r^2}
      \bigl(2|(1-q)(1-4q)|B(u)+|q(7q-5)|\,|uB'(u)|
      +q^2|u^2B''(u)|\bigr)\\
    &\leq\frac{C\varepsilon}{1+r^2}.
\end{align}
}
Finally, since $|z|\leq v$, we obtain
\begin{align}\label{estimate3}
    |a_z|
    &\leq\frac{\varepsilon}{v}
      \bigl(|uP'(u)|+|vP'(v)|\bigr)\leq\frac{C\varepsilon}{v}.
\end{align}

Using estimates \eqref{estimate1} \eqref{estimate2} \eqref{estimate3}, we can now prove the remaining four inequalities \eqref{cond:pert-radial} \eqref{cond:pert-height} \eqref{cond:pert-mixed} \eqref{cond:pert-sphere} in condition \ref{v}. 

For \eqref{cond:pert-radial}, by \eqref{estimate2}, $w<1/r$ and $\kappa\geq\frac{1}{4(1+r^2)}$, we have
\begin{align}\label{terms_r}
    |a_{rr}|+|b_{rr}+2wb_r|
    &\leq |a_{rr}|+|b_{rr}|+\frac{2|b_r|}{r}\\
    &\leq\frac{C\varepsilon}{1+r^2}\\
    &\leq C\varepsilon\kappa.
\end{align}

Next, for \eqref{cond:pert-height} using \eqref{estimate1}, \eqref{estimate2}, \eqref{estimate3} and $r^2/(1+r^2)\leq1$, we obtain
\begin{align*}
    (a+b)(|a_{rr}|+w|a_r|)
    &\leq9\varepsilon
      \left(|a_{rr}|+\frac{|a_r|}{r}\right)
    \leq\frac{C\varepsilon^2W}{1+r^2},\\[6pt]
    |a_rb_r|
    &\leq\frac{C\varepsilon^2r^2W^2}{(1+r^2)^2}
    \leq\frac{C\varepsilon^2W}{1+r^2},\\[6pt]
    2|a_zb_z|
    &=2v|a_z|\frac{|b_z|}{v}
    \leq\frac{C\varepsilon^2W}{1+r^2}.
\end{align*}
Adding these estimates together with \eqref{L-star-lower} yields
\begin{align}\label{terms_z}
    &(a+b)(|a_{rr}|+w|a_r|)
      +|a_rb_r|+2|a_zb_z|\\
    &\qquad\leq\frac{C\varepsilon^2W}{1+r^2}\\
    &\qquad\leq C\varepsilon L_*.
\end{align}

For \eqref{cond:pert-mixed}, by \eqref{estimate1} we have
\[
    r|a_r|
    \leq\frac{C\varepsilon r^2W}{1+r^2}
    =C\varepsilon qW
    \leq C\varepsilon.
\]
Thus, for $0<\varepsilon\leq1$,
\begin{align*}
    |b_{rz}+wb_z|+|a_rb_z|
    &\leq |b_{rz}|+w|b_z|+|a_r||b_z|\\
    &\leq |b_{rz}|+(1+r|a_r|)\frac{|b_z|}{r}\\
    &\leq\frac{C\varepsilon W}{1+r^2}.
\end{align*}
Squaring, using $W^2\leq W$ and \eqref{L-star-lower}, we obtain:
\begin{align}\label{terms_mixed}
    \bigl(|b_{rz}+wb_z|+|a_rb_z|\bigr)^2
    &\leq\frac{C\varepsilon^2W^2}{(1+r^2)^2}\\
    &\leq\frac{C\varepsilon^2W}{(1+r^2)^2}\\
    &\leq C\varepsilon\kappa L_*.
\end{align}

Finally, by \eqref{estimate1} and \eqref{estimate2}, we have
\begin{align}\label{terms_sph}
    r\bigl(|b_r|+2|b_z|\bigr)
    &=r^2\left(\frac{|b_r|}{r}
      +2\frac{|b_z|}{r}\right)\\
    &\leq\frac{C\varepsilon r^2}{1+r^2}\\
    &=C\varepsilon q.
\end{align}

Taking $C$ to be the largest of the four constants in \eqref{terms_r} \eqref{terms_z} \eqref{terms_mixed} \eqref{terms_sph}, choose $0<\varepsilon_0\leq1$ such that
\[
    C\varepsilon_0\leq\frac{1}{64}.
\]
Then \eqref{cond:pert-radial}--\eqref{cond:pert-sphere}
hold for all $r>0$ and $z\in\mathbb R$ whenever $0<\varepsilon\leq\varepsilon_0$. This completes the verification of condition \ref{v}.
\end{proof}

\begin{rem}
Compared with \cite[Section 5]{Xue_busemann_3}, the new ingredients here are the estimate in \eqref{terms_sph} and the lower bound of $L_0$ in \eqref{L-star-lower}, the latter one needs the estimate in \eqref{P'_B''}.
\end{rem}
\bibliographystyle{plainurl} 
\bibliography{references}
\end{document}